\documentclass[12pt,reqno]{amsart}

\usepackage{times}
\usepackage{amssymb,amsmath,amsfonts,amsthm,mathrsfs}
\usepackage{comment}
\usepackage{hyperref}
\usepackage[inner=1.0in,outer=1.0in,bottom=1.0in,top=1.0in]{geometry}

\newtheorem{theorem}{Theorem}[section]

\newtheorem{proposition}[theorem]{Proposition}
\newtheorem{lemma}[theorem]{Lemma}

\numberwithin{equation}{section}

\newcommand{\eps}{\varepsilon}

\newcommand{\HH}{\mathbb H}
\newcommand{\QQ}{\mathbb Q}
\newcommand{\RR}{\mathbb R}

\newcommand{\ZZ}{\mathbb Z}

\DeclareMathOperator{\Sym}{Sym}
\DeclareMathOperator{\PSL}{PSL}

\title{Effective quantum unique ergodicity for Hecke-Maass cusp Forms}

\author[P. Zenz]{Peter Zenz}
\address{Department of Mathematics, Brown University, Providence, RI 02912}
\email{peter\_zenz@brown.edu}

\begin{document}

\begin{abstract}
We give an effective rate of equidistribution for the mass of
Hecke--Maass cusp forms on the modular surface.
For every $L^2$-normalized form $\phi$ of spectral parameter $T$, we
obtain an error of $O_\psi((\log(3+T))^{-10^{-46}})$ against any fixed
smooth, compactly supported test function $\psi$. We adapt the method
of Holowinsky and Soundararajan for holomorphic cusp forms. When
$L(1,\Sym^2\phi)$ is small, we use an eighth moment bound for Hecke
eigenvalues, obtained from the fourth symmetric power, to estimate
shifted sums without assuming the Ramanujan conjecture. In the
complementary range we use the weak subconvexity estimates of
Soundararajan and Thorner.
\end{abstract}

\maketitle

\section{Introduction}\label{sec-intro}

How is the mass of a Hecke--Maass cusp form on the modular surface
$X=\PSL_2(\ZZ)\backslash\HH$ distributed as its Laplace eigenvalue tends
to infinity? Arithmetic quantum unique ergodicity asserts that the
mass of an $L^2$-normalized form becomes equidistributed with respect
to hyperbolic area. This is the arithmetic analogue on the
noncompact surface $X$ of the
quantum unique ergodicity conjecture of Rudnick and Sarnak \cite{RS}
for compact negatively curved manifolds. Lindenstrauss
\cite[Theorem~1.4]{Lin} showed that any limiting mass distribution is a
constant multiple of hyperbolic area. Soundararajan
\cite[Theorem~1 and Proposition~2]{CUSP} excluded escape of mass into
the cusp, completing the proof of arithmetic quantum unique ergodicity.

In this paper we give an effective rate of convergence. We write
$d\mu(z)=dx\,dy/y^2$ for the hyperbolic area element at $z=x+iy$,
so that $\mu(X)=\pi/3$. We use the positive Laplacian $\Delta=-y^2(\partial_x^2+\partial_y^2)$ and write
$T\ge0$ for the spectral parameter.

\begin{theorem}\label{th-main}
Fix $\psi\in C_c^\infty(X)$. For every weight-zero, level-one Hecke--Maass
cusp form $\phi$ of either parity, normalized by
$\int_X|\phi|^2d\mu=1$ and satisfying
$\Delta\phi=(1/4+T^2)\phi$, one has
\begin{equation}\label{eq-main}
 \int_X\psi(z)|\phi(z)|^2\,d\mu(z)
 =\frac3\pi\int_X\psi(z)\,d\mu(z)
  +O_\psi\bigl((\log(3+T))^{-10^{-46}}\bigr).
\end{equation}
The implied constant is effective and independent of $\phi$.
\end{theorem}

\noindent\emph{Remark.}
Bingrong Huang, Jesse Thorner, and the author each independently obtained
an effective form of quantum unique ergodicity with a logarithmic saving.
The three of us are currently preparing a joint paper on this problem.

\smallskip
Averaging over the Laplace eigenvalue, Luo and Sarnak
\cite[Theorems~1.2 and~1.5]{LS} obtained a power saving in mean square
both for the error in \eqref{eq-main} and for the discrepancy over
injective geodesic balls. For the latter, Humphries and Thorner
\cite[Corollary~2.2]{HT} proved an analogous bound on averaging over
both the level and the Laplace eigenvalue.

Soundararajan \cite[p.~1477]{Sou} observed that combining weak
subconvexity with the large sieve could give equidistribution for all
but $O_\eps(M^\eps)$ forms of Laplace eigenvalue at most $M$.
Thorner \cite[Theorem~1.1]{SP} proved a logarithmic saving for a fixed
test function outside an exceptional set of size $(\log M)^{O(1)}$
and related effective equidistribution to Landau--Siegel zeros.

Our proof follows the approach of Holowinsky and Soundararajan
\cite[Theorems~1--3]{HS} for holomorphic cusp forms. To treat every
Maass form without the Ramanujan--Petersson assumption on the Fourier coefficients, we combine the weak subconvexity estimates of
Soundararajan and Thorner \cite[Corollary~2.7]{ST} with a uniform
bound for shifted sums when $L(1,\Sym^2\phi)$ is small. We have made
no attempt to optimize the exponent in Theorem~\ref{th-main}.

\subsection{The spectral approach}

Write $\langle f,g\rangle=\int_X f\overline g\,d\mu$ for the Petersson
inner product on $X$ and $\bar\psi=(3/\pi)\langle\psi,1\rangle$ for
the mean of $\psi$. Let $u_j$ run over a real orthonormal Hecke
basis of cusp forms and put $E_r(z)=E(z,1/2+ir)$ as in
Section~\ref{sec-prelim}. Expanding $\psi$ spectrally gives
\begin{equation}\label{Spectral_expansion}
 \langle\psi\phi,\phi\rangle
 =\bar\psi+\sum_j\langle\psi,u_j\rangle\langle u_j\phi,\phi\rangle
 +\frac1{4\pi}\int_{\RR}
     \langle\psi,E_r\rangle\langle E_r\phi,\phi\rangle\,dr.
\end{equation}
We subtract $\bar\psi$ and take absolute values in
\eqref{Spectral_expansion}. Since the spectral coefficients of
$\psi\in C_c^\infty(X)$ decay rapidly, it suffices to save a power
of $\log T$ in the two types of periods, allowing polynomial growth
in the spectral parameters of $u_j$ and $E_r$.
The periods against odd $u_j$ vanish because $|\phi|^2$ is even.

For fixed even $u=u_j$ and $r\in\RR$, Watson's formula
\cite[Theorem~3]{W} and Rankin--Selberg unfolding give, as $T\to\infty$,
\begin{equation}\label{bounds}
 \begin{aligned}
 |\langle u\phi,\phi\rangle|^2
 &\ll_u\frac{|L(1/2,\Sym^2\phi\times u)|}
                  {T L(1,\Sym^2\phi)^2} \quad \text{and}\quad
 |\langle E_r\phi,\phi\rangle|^2
 \ll_r\frac{|L(1/2+ir,\Sym^2\phi)|^2}
                  {T L(1,\Sym^2\phi)^2}.
 \end{aligned}
\end{equation}
The analytic conductors are of order $T^4$ and $T^2$, respectively.
Sharp convexity \cite[(5.5)]{ST}, following Heath-Brown \cite{HBConvexity},
bounds the two $L$-values by $O_u(T)$ and $O_r(T^{1/2})$. Thus
\eqref{bounds} gives only $O_{u,r}(L(1,\Sym^2\phi)^{-1})$ for each period.

Watson \cite[Theorem~4 and Corollary~1]{W} showed that uniform
subconvexity bounds for the triple product $L$-functions attached
to these periods would give a power saving in \eqref{eq-main}.
The unconditional weak subconvexity estimates of Soundararajan and Thorner
\cite[Corollary~2.7 and Example~3]{ST} save a factor of at least
$(\log(3+T))^{\sigma/2}$ in each period, where
$\sigma=(10^{17}\cdot6^3)^{-1}$. Tracking the dependence on $u$ and $r$
in Subsection~\ref{sec-spectral}, we sum the expansion to obtain
\begin{equation}\label{eq-spectral-overview}
 \left|\int_X\psi(z)|\phi(z)|^2\,d\mu(z)
       -\frac3\pi\int_X\psi(z)\,d\mu(z)\right|
 \ll_\psi\frac{(\log(3+T))^{-\sigma/2}}{L(1,\Sym^2\phi)}.
\end{equation}
This proves Theorem~\ref{th-main} in the range
\[
 L(1,\Sym^2\phi)\ge(\log(3+T))^{-2b},\qquad b=10^{-21}.
\]

\subsection{The shifted-sum approach}

For smaller values of $L(1,\Sym^2\phi)$ we expand $\phi$ in a Fourier
series. Following Holowinsky, we take absolute values of the shifted
products $\lambda_\phi(n)\lambda_\phi(n+h)$, $h\ne0$. The heuristic
is that the Sato--Tate mean of $|\lambda_\phi(p)|$ is $8/(3\pi)<1$,
so multiplicativity alone should yield a saving. For a fixed Maass
form and a fixed shift, Holowinsky \cite[Theorem~1 and \S1.3]{H}
proved such a logarithmic saving unconditionally.

The difficulty is to make the estimate uniform as the form varies.
For holomorphic forms, Holowinsky \cite[Theorem~1.2 and (31)]{HMass} used
Deligne's bound $|\lambda_f(n)|\le d(n)$, where $d(n)$ is the divisor
function, to control the contribution of the large prime factors of
$n$ and $n+h$. Nelson \cite[Theorem~3.10]{Nel} removed the factor
$d(|h|)$ from Holowinsky's bound. For a related approach via the work
of Nair and of Nair and Tenenbaum, see Holowinsky's remark following
\cite[Theorem~1.2]{HMass}.

For Maass forms the corresponding divisor bound is open. We replace
it by an eighth moment estimate and obtain the following bound,
uniform in both $\phi$ and $h$.

\begin{proposition}\label{th-shift}
Write $\lambda(n)=\lambda_\phi(n)$ for the Hecke eigenvalues, with
$\lambda(1)=1$, and let $\gamma=b^2/12$. For sufficiently large $T$,
suppose that $L(1,\Sym^2\phi)<(\log(3+T))^{-2b}$. If
$3+T\le x\le(3+T)^2$ and $h$ is an integer with $1\le h\le x$, then
\begin{equation}\label{eq-shift}
 \frac{1}{xL(1,\Sym^2\phi)}
 \sum_{1\le n\le x}|\lambda(n)\lambda(n+h)|
 \ll (\log x)^{-\gamma}.
\end{equation}
The implied constant and the threshold for $T$ are absolute and effective.
\end{proposition}

Write $S_h(x)$ for the sum in \eqref{eq-shift} before normalization.
To see why the eighth moment enters, let us first take $h=1$.
For a parameter $z$, factor each positive integer as $m=a_mb_m$,
where $a_m$ is composed of primes up to $z$ and $b_m$ of primes
greater than $z$. Multiplicativity and H\"older's inequality give
\[
 \begin{aligned}
 \frac{S_1(x)}{x}
 &=\frac1x\sum_{n\le x}
   \underbrace{|\lambda(a_n)\lambda(a_{n+1})|}_{\text{smooth parts}}\,
   \underbrace{|\lambda(b_n)|\,|\lambda(b_{n+1})|}_{\text{rough parts}}\\
 &\le\left(\frac1x\sum_{n\le x}
           |\lambda(a_n)\lambda(a_{n+1})|^{4/3}\right)^{3/4}
     \left(\frac1x\sum_{n\le x}|\lambda(b_n)|^8\right)^{1/8}
     \left(\frac1x\sum_{n\le x}|\lambda(b_{n+1})|^8\right)^{1/8}.
 \end{aligned}
\]
We take $z=x^{1/u}$ with $u\to\infty$ and $u=o(\log\log x)$.
The eighth moment estimate obtained from
$L(s,\Sym^4\phi\times\Sym^4\phi)$ bounds each of the last two
averages by $e^{O(u)}=(\log x)^{o(1)}$.

For each prime $p\le z$, the condition $p\mid n(n+1)$ singles out
two residue classes modulo $p$. Thus, on taking the $3/4$ power,
we expect the first factor to be at most
\[
 (\log x)^{o(1)}\exp\left\{\frac32\sum_{p\le z}
                 \frac{|\lambda(p)|^{4/3}-1}{p}\right\}.
\]
Since $\log\log z=\log\log x-\log u$, Lemma~\ref{l-adj} and
Mertens' theorem give
\[
 \sum_{p\le z}\frac{\lambda(p)^2-1}{p}
 \le \log L(1,\Sym^2\phi)+\log u+O(1).
\]
By concavity of $t^{2/3}$, the tangent at $1$ gives
$\frac32(|\lambda(p)|^{4/3}-1)\le\lambda(p)^2-1$.
This would recover just the factor
$L(1,\Sym^2\phi)$ in the denominator of \eqref{eq-shift}.
To obtain a saving, we take the tangent at $t=(1+b)^{-3}$, which gives
\[
 \frac32\bigl(|\lambda(p)|^{4/3}-1\bigr)
 \le (1+b)\bigl(\lambda(p)^2-1\bigr)+\frac32 b^2.
\]
Summing with weight $1/p$ and exponentiating, we gain a factor
$L(1,\Sym^2\phi)^{1+b}$ at a cost of $(\log x)^{3b^2/2+o(1)}$,
where we have absorbed $u^{1+b}=(\log x)^{o(1)}$.

In Section~\ref{sec-arithmetic} we carry out this argument for general
$h$. After removing the terms with large smooth parts, we use an
upper-bound sieve to obtain \eqref{eq-smoothsum}. This gives, uniformly
for $1\le h\le x$,
\[
 \frac{S_h(x)}{xL(1,\Sym^2\phi)}
 \ll L(1,\Sym^2\phi)^b(\log x)^{3b^2/2+o(1)}
 \ll(\log x)^{-b^2/2+o(1)},
\]
where the last bound follows from
$L(1,\Sym^2\phi)^b\ll(\log x)^{-2b^2}$ by the small-value hypothesis
and $x\le(3+T)^2$. This suffices for $\gamma=b^2/12$.

To deduce Theorem~\ref{th-main} in this range, we adapt Holowinsky's
argument \cite[Appendix~A]{H}. In Subsection~\ref{sec-geometry} we
subtract the mean of $\psi$ before unfolding an incomplete Eisenstein
series. At heights $y\asymp1/Y$, the Fourier decay of $\psi$ gives
each shift $h\ge1$ a weight $\ll_\psi\min\{1,(Y/h)^4\}$. Since
\eqref{eq-shift} is uniform in $h$, summing over shifts costs only
a factor of $O_\psi(Y)$. The choice ${Y=(\log(3+T))^{\gamma/10}}$ gives a
logarithmic saving both in this sum and in the unfolding error.
\section{Preliminaries}\label{sec-prelim}

Let $\phi$ be a form as in Theorem~\ref{th-main}, and write
$\lambda(n)=\lambda_\phi(n)$. Its Fourier expansion is
\cite[\S1.1, (6)]{H}
\begin{equation}\label{eq-fourier}
 \phi(x+iy)=\sqrt y\sum_{n\ne0}
     \rho_\phi(n)K_{iT}(2\pi|n|y)e(nx),\qquad e(t)=e^{2\pi it}.
\end{equation}
For $n\ge1$ the coefficients satisfy
\[
 \rho_\phi(n)=\rho_\phi(1)\lambda(n),\qquad
 \rho_\phi(-n)=(-1)^\kappa\rho_\phi(n),
\]
where $\kappa=0$ for even forms and $\kappa=1$ for odd forms.
The normalization $\langle\phi,\phi\rangle=1$ gives
\begin{equation}\label{eq-rho-normalization}
 |\rho_\phi(1)|^2=\frac{2\cosh(\pi T)}{L(1,\Sym^2\phi)}.
\end{equation}

The Hecke eigenvalues are real and satisfy the relations
\cite[\S1.1]{H}
\[
 \lambda(m)\lambda(n)=\sum_{d\mid(m,n)}\lambda(mn/d^2),\qquad
 \lambda(p^j)=\sum_{i=0}^j\alpha_p^{j-2i},\qquad\lambda(1)=1,
\]
where $\alpha_p,\alpha_p^{-1}$ are the Satake parameters at $p$.
The bound of Kim and Sarnak \cite[Appendix 2, Proposition 2]{Kim},
with $\theta=7/64$, gives
\begin{equation}\label{eq-theta}
 \max(|\alpha_p|,|\alpha_p^{-1}|)\le p^\theta,\qquad
 |\lambda(p^j)|\le(j+1)p^{j\theta}.
\end{equation}
We will also use the Rankin--Selberg identity \cite[(58)]{H}
\begin{equation}\label{eq-square-series}
 \sum_{n\ge1}\frac{\lambda(n)^2}{n^s}
   =\frac{\zeta(s)L(s,\Sym^2\phi)}{\zeta(2s)},\qquad\Re s>1,
\end{equation}
with absolute convergence in this half-plane.

Write $\Gamma=\PSL_2(\ZZ)$ and let $\Gamma_\infty$ be the stabilizer
of infinity in $\Gamma$. Define the Eisenstein series by
\[
 E(z,s)=\sum_{\gamma\in\Gamma_\infty\backslash\Gamma}
           \Im(\gamma z)^s,\qquad\Re s>1,
\]
and use its meromorphic continuation elsewhere. With
$\xi(s)=\pi^{-s/2}\Gamma(s/2)\zeta(s)$, its constant term and residue
are \cite[(76)--(77)]{H}
\begin{equation}\label{eq-scattering}
 y^s+\varphi(s)y^{1-s},\qquad
 \varphi(s)=\frac{\xi(2s-1)}{\xi(2s)},\qquad
 \mathop{\rm Res}_{s=1}E(z,s)=\frac3\pi.
\end{equation}
The functional equation of $\xi$ gives $|\varphi(1/2+ir)|=1$,
including $r=0$ by continuation. For
$I_T(s)=\int_0^\infty K_{iT}(w)^2w^{s-1}\,dw$, the classical
Mellin transform \cite[(105)]{H} gives
\begin{equation}\label{eq-mellin}
 \begin{split}
 I_T(s)&=2^{s-3}
 \frac{\Gamma(s/2)^2\Gamma(s/2+iT)\Gamma(s/2-iT)}{\Gamma(s)},
 \qquad\Re s>0,\\
 I_T(1)&=\frac{\pi^2}{4\cosh(\pi T)}.
 \end{split}
\end{equation}

We choose the Hecke basis $\{u_j\}$ to consist of forms of definite
parity. The spectral expansion of $\psi$ in $L^2(X)$ is
\begin{equation}\label{eq-spec}
 \psi(z)=\bar\psi+\sum_j\langle\psi,u_j\rangle u_j(z)
        +\frac1{4\pi}\int_{\RR}\langle\psi,E_r\rangle E_r(z)\,dr.
\end{equation}
Taking the inner product with $|\phi|^2\in L^2(X)$ gives
\eqref{Spectral_expansion} as in \cite[(1.1)]{SP}, with absolute
convergence of the sum and integral by Cauchy--Schwarz and Plancherel.

At level one the analytic conductor of $\pi$ is
$C(\pi)=\prod_j(1+|\mu_j|)$, where the $\mu_j$ are its archimedean
parameters \cite[(1.7)]{ST}.
The lifts $\Sym^2\phi$ and $\Sym^4\phi$ exist by
Gelbart--Jacquet \cite[Theorem~9.3]{GJ} and Kim \cite[Theorem~B]{Kim}.
Both are cuspidal: the exceptional cases in \cite[Theorem~9.3]{GJ}
and \cite[Theorem~3.3.7]{KS} would give a nontrivial finite-order
self-twist of $\phi$, $\Sym^2\phi$, or $\Sym^3\phi$.
At level one the twisting character would be unramified at every
finite prime, whereas a finite-order Hecke character of $\QQ$ with
this property is trivial.
The lifts are self-dual since $\phi$ has trivial central character,
and $\Sym^2\phi$ has archimedean parameters $0,\pm2iT$.
Their analytic properties and those of their Rankin--Selberg
convolutions are recorded in \cite[\S\S1--3, Proposition~2.5]{ST}.
In particular, $L(s,\pi\times\widetilde\pi)$ has a simple pole at
$s=1$ for either cuspidal lift.
\section{The absolute shifted sum}\label{sec-arithmetic}

A small value of $L(1,\Sym^2\phi)$ forces a deficit in the prime
second moment of $\lambda(p)$. We first prove this estimate together
with the eighth moment bound needed to control the rough parts.

\begin{lemma}[Prime estimates]\label{l-adj}
Let $T\ge1$, $3+T\le x\le(3+T)^2$, and
$\eta=1/\log(3x)$.
Uniformly in $\phi$ and $x$,
\begin{equation}\label{eq-compare}
 \log L(1+\eta,\Sym^2\phi)=\log L(1,\Sym^2\phi)+O(1),\qquad
 L(1,\Sym^2\phi)^{-1}\ll\log(3+T),
\end{equation}
and
\begin{equation}\label{eq-global2}
 \sum_{n\le2x}|\lambda(n)|^2\ll xL(1,\Sym^2\phi)\log x.
\end{equation}
For $2\le z\le3x$ we have
\begin{equation}\label{eq-deficit}
 \mathcal P_2(z):=\sum_{p\le z}\frac{\lambda(p)^2}{p}
 \le\log\log x+\log L(1,\Sym^2\phi)+O(1).
\end{equation}
For all the forms under consideration,
\begin{equation}\label{eq-prime8}
 \sum_{p\le3x}\frac{(1+|\lambda(p)|^8)\log p}{p}\ll\log x.
\end{equation}
All implied constants are absolute and effective.
\end{lemma}
\begin{proof}
The second estimate in \eqref{eq-compare} is due to Goldfeld, Hoffstein
and Lieman \cite[Main Theorem]{GHL}. At level one $\phi$ is non-dihedral
and its adjoint lift is $\Sym^2\phi$.

To prove the first estimate, put $s_0=1+\eta$. Since
$\eta\asymp1/\log(3+T)$, it suffices to show that
\[
 \left|\frac{L'}L(s,\Sym^2\phi)\right|\ll\log(3+T)
 \qquad(1\le s\le s_0).
\]
At $s_0$ we use the Euler product for $\zeta(s)L(s,\Sym^2\phi)$.
In the logarithm of this product the coefficient of $p^{-js}$ is
\[
 \frac{(\alpha_p^j+\alpha_p^{-j})^2}{j}\ge0.
\]
Differentiating the series at $s_0$ therefore gives
\[
 \frac{L'}L(s_0,\Sym^2\phi)
 \le -\frac{\zeta'}{\zeta}(s_0)\ll\eta^{-1}\ll\log(3+T).
\]

Let $\rho$ run over the nontrivial zeros of $L(s,\Sym^2\phi)$.
By Hadamard factorization and Stirling's formula \cite[(3.3)]{ST},
for $1\le s\le s_0$ we have
\begin{equation}\label{eq-had}
 \sum_\rho\Re\frac1{s-\rho}
 =\frac{L'}L(s,\Sym^2\phi)+O(\log(3+T)).
\end{equation}
In particular, the sum on the left is $O(\log(3+T))$ at $s=s_0$.

To extend this bound to the entire interval, we apply Brumley's
zero-free region \cite[Appendix, Theorem~A.1]{HB} to $\Sym^2\phi$
and the trivial character. Goldfeld, Hoffstein and Lieman
\cite[p.~180]{GHL} exclude the possible exceptional real zero.
Since $C(\Sym^2\phi)\asymp(1+2T)^2$, every nontrivial zero $\rho$
therefore satisfies
\[
 |1-\rho|\gg\frac1{\log(3+T)}.
\]
For $1\le s\le s_0$ we have
$\eta\ll|1-\rho|\le|s-\rho|$, so
$|s_0-\rho|\le|s-\rho|+\eta\ll|s-\rho|$. It follows that
\[
 0\le\Re\frac1{s-\rho}
 =\frac{s-\Re\rho}{|s-\rho|^2}
 \ll\frac{s_0-\Re\rho}{|s_0-\rho|^2}
 =\Re\frac1{s_0-\rho}.
\]
Summing over $\rho$ and applying \eqref{eq-had} gives the desired
bound for the logarithmic derivative. Integration from $1$ to $s_0$
proves the first estimate in \eqref{eq-compare}.

For \eqref{eq-global2} we use the Rankin--Selberg identity
\eqref{eq-square-series} together with \eqref{eq-compare} to obtain
\[
 \sum_{n\le2x}|\lambda(n)|^2
 \le (2x)^{s_0}\frac{\zeta(s_0)L(s_0,\Sym^2\phi)}{\zeta(2s_0)}
 \ll xL(1,\Sym^2\phi)\log x,
\]
since $(2x)^\eta\le e$ and $\zeta(s_0)\asymp\log x$.

To prove \eqref{eq-deficit}, we use positivity once more. The
coefficient of $p^{-s}$ in the negative logarithmic derivative of
$\zeta(s)L(s,\Sym^2\phi)$ is $\lambda(p)^2\log p$. Since
$p^\eta\le e$ for $p\le3x$, we obtain
\[
 \sum_{p\le3x}\frac{\lambda(p)^2\log p}{p}
 \le e\left(-\frac{\zeta'}{\zeta}(s_0)
            -\frac{L'}L(s_0,\Sym^2\phi)\right)\ll\log x.
\]
Using $1-p^{-\eta}\le\eta\log p$, we conclude that for $2\le z\le3x$,
\[
 \begin{aligned}
 \mathcal P_2(z)
 &=\sum_{p\le z}\frac{\lambda(p)^2}{p^{1+\eta}}+O(\eta\log x)\\
 &\le\log\{\zeta(s_0)L(s_0,\Sym^2\phi)\}+O(1)\\
 &=\log\log x+\log L(1,\Sym^2\phi)+O(1).
 \end{aligned}
\]

It remains to estimate the eighth moment. The weight $\log p$ in
\eqref{eq-prime8} allows us to use the logarithmic derivative of
$L(s,\Sym^4\phi\times\Sym^4\phi)$. The simple pole at $s=1$ then
contributes just $\eta^{-1}$ to the bound at $s_0$, independently
of the residue.

We apply the bound of Soundararajan and Thorner
\cite[Lemma~2.3, (2.14)]{ST} to the cuspidal self-dual lift
$\Sym^4\phi$. Since its archimedean parameters are $0,\pm2iT,\pm4iT$,
we obtain
\[
 -\frac{L'}L(s_0,\Sym^4\phi\times\Sym^4\phi)
 \ll\eta^{-1}+\log C(\Sym^4\phi\times\Sym^4\phi)\ll\log x.
\]
The Dirichlet coefficients on the left are nonnegative. Keeping only
the prime terms and using $p^\eta\le e$ for $p\le3x$, we obtain
\[
 \sum_{p\le3x}\frac{|\lambda_{\Sym^4\phi}(p)|^2\log p}{p}
 =\sum_{p\le3x}\frac{|\lambda(p)^4-3\lambda(p)^2+1|^2\log p}{p}
 \ll\log x.
\]
The estimate \eqref{eq-prime8} now follows from Mertens' theorem
\cite[(3.3)]{TT} and the elementary inequality
\[
 |t|^8\ll1+|t^4-3t^2+1|^2.
\]
In particular, since $\log p\ge\log z$ for $p>z$, we obtain
\[
 \sum_{z<p\le2x}\frac{|\lambda(p)|^8}{p}
 \ll\frac{\log x}{\log z}.\qedhere
\]
\end{proof}

\begin{proof}[Proof of Proposition~\ref{th-shift}]
Put $\ell=\log\log x$ and write $z=x^{1/u}$. We shall lose a
factor $e^{O(u)}$ in estimating the rough parts, whereas discarding
large smooth parts will save a factor $e^{u\log u/20}$ at a cost of
$e^{O(\ell)}$. We therefore take
\[
 u=\frac{\ell}{\sqrt{\log\ell}},
\]
so that $u=o(\ell)$ and $\ell=o(u\log u)$.
For each positive integer $n$, write $n=a_nb_n$, where
\[
 a_n=\prod_{\substack{p^\nu\parallel n\\p\le z}}p^\nu,
 \qquad
 b_n=\prod_{\substack{p^\nu\parallel n\\p>z}}p^\nu.
\]
By multiplicativity,
$\lambda(n)=\lambda(a_n)\lambda(b_n)$.

\smallskip\noindent\emph{Estimating the rough parts.}
By the Hecke relations and \eqref{eq-theta},
$|\lambda(p^j)|\le j(1+|\lambda(p)|)p^{(j-1)\theta}$ for $j\ge1$.
Since $8\theta=7/8<1$, we obtain
\begin{equation}\label{eq-rep}
 \sum_{j\ge1}\frac{|\lambda(p^j)|^k}{p^j}
 \ll\frac{1+|\lambda(p)|^8}{p}\qquad(k=2,8).
\end{equation}
Hence by multiplicativity,
\[
 \sum_{\substack{d\le2x\\p\mid d\Rightarrow p>z}}
       \frac{|\lambda(d)|^k}{d}
 \le\exp\left\{C\sum_{z<p\le2x}\frac{1+|\lambda(p)|^8}{p}\right\}
 \le e^{O(u)}.
\]
The logarithmic weight in \eqref{eq-prime8} is important here.
Since $\log p\ge\log z$ throughout the sum, the exponent is
$O(\log x/\log z)=O(u)=o(\ell)$. A bound of $O(\ell)$ alone would
allow a loss of a fixed power of $\log x$, which could outweigh
the saving in \eqref{eq-shift}.

Keeping $z$ fixed, we deduce that
\begin{equation}\label{eq-rough-moments}
 \sum_{n\le w}|\lambda(b_n)|^k\le w e^{O(u)}
 \qquad(1\le w\le2x,\ k=2,8),
\end{equation}
as each value $b_n=d$ occurs at most $w/d$ times.

\smallskip\noindent\emph{Removing large smooth parts.}
Write $S_h^{\mathrm{good}}(x)$ for the part of $S_h(x)$ with
$a_n,a_{n+h}\le x^{1/10}$.
For the remaining terms, multiplicativity and the preceding bound
for the harmonic sum give
\[
 \sum_{\substack{n\le2x\\a_n>x^{1/10}}}|\lambda(n)|^2
 \le 2xe^{O(u)}
 \sum_{\substack{a>x^{1/10}\\p\mid a\Rightarrow p\le z}}
       \frac{|\lambda(a)|^2}{a}.
\]
Put $\alpha=(\log u)/(2\log z)$. By Rankin's trick,
multiplicativity and the Kim--Sarnak bound, we obtain
\[
 \begin{split}
 \sum_{\substack{a>x^{1/10}\\p\mid a\Rightarrow p\le z}}
 \frac{|\lambda(a)|^2}{a}
 &\le x^{-\alpha/10}
 \prod_{p\le z}\left(1+\sum_{j\ge1}
 \frac{|\lambda(p^j)|^2}{p^{j(1-\alpha)}}\right)\\
 &\ll \exp\left\{-\frac{u\log u}{20}
 +\sum_{p\le z}\frac{\lambda(p)^2}{p^{1-\alpha}}\right\}.
 \end{split}
\]
Here the terms with $j\ge2$ contribute $O(1)$ to the logarithm
since $2(1-\alpha-2\theta)>3/2$ for large $x$.
For $p\le z$, convexity gives $p^\alpha-1\le\sqrt u\log p/\log z$.
By H\"older's inequality, Mertens' theorem,
\eqref{eq-deficit} and \eqref{eq-prime8}, we have
\[
 \sum_{p\le z}\frac{\lambda(p)^2}{p^{1-\alpha}}
 \ll \mathcal P_2(z)+
 \frac{\sqrt u}{\log z}(\log z)^{3/4}(\log x)^{1/4}
 \ll\ell.
\]
In the last bound we used $L(1,\Sym^2\phi)<1$ and $u^{3/4}\ll\ell$.
Since $\ell=o(u\log u)$, it follows that
\begin{equation}\label{eq-bad}
 \sum_{\substack{n\le2x\\a_n>x^{1/10}}}|\lambda(n)|^2
 \ll_B x(\log x)^{-B}
\end{equation}
for any fixed $B>0$. Since $n+h\le2x$, Cauchy--Schwarz,
\eqref{eq-bad} and \eqref{eq-global2} give
\[
 \frac{S_h(x)-S_h^{\mathrm{good}}(x)}{xL(1,\Sym^2\phi)}
 \ll\frac{(\log x)^{(1-B)/2}}{L(1,\Sym^2\phi)^{1/2}}
 \ll(\log x)^{1-B/2},
\]
where the last estimate follows from \eqref{eq-compare}. Taking $B=18$
gives
\[
 S_h(x)=S_h^{\mathrm{good}}(x)
 +O\bigl(xL(1,\Sym^2\phi)(\log x)^{-8}\bigr).
\]

\smallskip\noindent\emph{The sieve estimate.}
We fix $g=(a_n,a_{n+h})$ before applying H\"older's inequality.
This shortens both rough moment sums by a factor of $g$.
The two factors $g^{-1/8}$ from taking eighth roots combine with
$g^{-3/4}$ from the sieve to give the full weight $1/g$.
For primes $p\le z$ dividing $h$, this weight supplies the denominator
$p$ in the second moment term $\lambda(p)^2/p$.
Throughout, $g$ runs over divisors of $h$ supported on primes at most
$z$. Let
\[
 \mathcal G_g=\{n\le x:a_n,a_{n+h}\le x^{1/10},
                         \ (a_n,a_{n+h})=g\},
\]
and put
\[
 G_{h,g}=\sum_{n\in\mathcal G_g}
             |\lambda(a_n)\lambda(a_{n+h})|^{4/3}.
\]
H\"older's inequality gives
\[
 \begin{split}
 S_h^{\mathrm{good}}(x)
 &\le\sum_{g\mid h}G_{h,g}^{3/4}
 \left(\sum_{n\in\mathcal G_g}|\lambda(b_n)|^8\right)^{1/8}
 \left(\sum_{n\in\mathcal G_g}|\lambda(b_{n+h})|^8\right)^{1/8}.
 \end{split}
\]
Since $g$ divides both $n$ and $n+h$ and $b_{gm}=b_m$, each
rough moment is at most $(2x/g)e^{O(u)}$ by \eqref{eq-rough-moments}.
Thus
\[
 S_h^{\mathrm{good}}(x)
 \ll x^{1/4}e^{O(u)}
       \sum_{g\mid h}\frac{G_{h,g}^{3/4}}{g^{1/4}}.
\]

We now estimate $G_{h,g}$ by fixing $a_n=d_1$ and
$a_{n+h}=d_2$. The congruences
\[
 n\equiv0\pmod{d_1},\qquad n\equiv-h\pmod{d_2}
\]
are compatible if and only if $(d_1,d_2)\mid h$, in which case
they determine an arithmetic progression modulo $[d_1,d_2]$.
For each prime $p\le z$ with $p\nmid 2d_1d_2h$, we must
additionally have $p\nmid n(n+h)$, which excludes two residue
classes of the progression parameter modulo $p$.

The progression parameter ranges over an interval of length
$x/[d_1,d_2]+O(1)\gg x^{4/5}$, which exceeds $z$ for large $x$.
With no exclusions at the other primes, the upper-bound sieve
\cite[Lemma~3.2]{TT} gives
\begin{equation}\label{eq-crt}
 \begin{split}
 \#\{n\le x:a_n=d_1,\ a_{n+h}=d_2\}
 &\ll \frac{x}{[d_1,d_2]}
 \prod_{\substack{p\le z\\p\nmid 2d_1d_2h}}
          \left(1-\frac2p\right)\\
 &\ll \frac{x}{[d_1,d_2]}
          \exp\{-2\ell+O(\log(2\ell))\},
 \end{split}
\end{equation}
where we used Mertens' theorem \cite[(3.6) with $m=1$]{TT},
$\log\log z=\ell-\log u$, and the standard estimate
\[
 \sum_{p\mid 2d_1d_2h}\frac1p\ll\log(2\ell),
\]
uniformly for $d_1,d_2\le x^{1/10}$ and $h\le x$.

Writing $d_i=ge_i$, we have $(e_1,e_2)=1$ and
$[d_1,d_2]=ge_1e_2$. Hence \eqref{eq-crt} yields
\[
 G_{h,g}
 \ll\frac{x}{g}\exp\{-2\ell+O(\log(2\ell))\}
 \sum_{e_1,e_2}
 \frac{|\lambda(ge_1)\lambda(ge_2)|^{4/3}}{e_1e_2},
\]
where $e_1,e_2\le x^{1/10}/g$ are coprime, supported on primes
at most $z$ and subject to the following restrictions.

For a prime $p\le z$, put $v=v_p(h)$
and $a=v_p(g)$. If $a<v$, then
$v_p(n)=v_p(n+h)=a$. If $a=v$, then at least one of
$v_p(n)$ and $v_p(n+h)$ equals $v$.
The corresponding local factor is therefore
\[
 F_p(a)=|\lambda(p^a)|^{8/3}
 +2\,\mathbf{1}_{a=v}|\lambda(p^a)|^{4/3}
          \sum_{j\ge1}\frac{|\lambda(p^{a+j})|^{4/3}}{p^j}.
\]
Extending the summation over $e_1,e_2$ to all integers
satisfying these restrictions, we obtain
\[
 G_{h,g}
 \ll\frac{x}{g}\exp\{-2\ell+O(\log(2\ell))\}
           \prod_{p\le z}F_p(v_p(g)).
\]
Substituting this bound into the estimate for $S_h^{\mathrm{good}}(x)$
and factoring the sum over $g$ gives
\[
 S_h^{\mathrm{good}}(x)
 \ll x\exp\left\{-\frac32\ell+O(u+\log(2\ell))\right\}
 \prod_{p\le z}
 \left(\sum_{a=0}^{v_p(h)}\frac{F_p(a)^{3/4}}{p^a}\right).
\]

For $p\nmid h$, \eqref{eq-theta} gives
\[
 \left(1+2\sum_{j\ge1}
                 \frac{|\lambda(p^j)|^{4/3}}{p^j}\right)^{3/4}
 \le
 \exp\left\{\frac32\frac{|\lambda(p)|^{4/3}}p
                   +O(p^{-41/24})\right\}.
\]

For primes $p\mid h$, writing $v=v_p(h)\ge1$, we have
\[
 \begin{split}
 \sum_{a=0}^v\frac{F_p(a)^{3/4}}{p^a}
 &\le \sum_{a=0}^v\frac{|\lambda(p^a)|^2}{p^a}+\frac{2^{3/4}|\lambda(p^v)|}{p^v}
 \left(\sum_{j\ge1}
              \frac{|\lambda(p^{v+j})|^{4/3}}{p^j}\right)^{3/4}.
 \end{split}
\]
By \eqref{eq-theta}, the second term is
\[
 \ll (v+1)^2p^{-v(1-2\theta)-3/4+\theta}
 \ll p^{-91/64},
\]
uniformly in $v\ge1$. Thus
\[
 \sum_{a=0}^v\frac{F_p(a)^{3/4}}{p^a}
 \le 1+\frac{\lambda(p)^2}{p}+O(p^{-91/64}).
\]
Multiplying the local estimates and applying Mertens' theorem gives
\begin{equation}\label{eq-smoothsum}
 \begin{split}
 S_h^{\mathrm{good}}(x)\ll x\exp\biggl\{
 &\frac32\sum_{\substack{p\le z\\p\nmid h}}
                \frac{|\lambda(p)|^{4/3}-1}{p}+\sum_{\substack{p\le z\\p\mid h}}
                \frac{\lambda(p)^2-1}{p}
 +O(u+\log(2\ell))\biggr\}.
 \end{split}
\end{equation}

\smallskip\noindent\emph{Exploiting the smallness of
$L(1,\Sym^2\phi)$.}
We compare the $4/3$-moment with the prime second moment.
The arithmetic-geometric mean inequality gives
\begin{equation}\label{eq-exp}
 \frac32 t^{4/3}\le (1+b)t^2+\frac{1}{2(1+b)^2}
 \qquad(t\ge0).
\end{equation}
In particular,
\[
 \frac32(t^{4/3}-1)
 \le (1+b)(t^2-1)+\frac{b^2(3+2b)}{2(1+b)^2}.
\]
In \eqref{eq-smoothsum} we apply this inequality at $p\nmid h$.
At $p\mid h$ we use $\lambda(p)^2-1\le (1+b)(\lambda(p)^2-1)+b$.
Since $\sum_{p\mid h}1/p\ll\log(2\ell)$, we obtain
\[
 \begin{split}
 S_h^{\mathrm{good}}(x)\ll x\exp\biggl\{
 &(1+b)\sum_{p\le z}\frac{\lambda(p)^2-1}{p}+\frac{b^2(3+2b)}{2(1+b)^2}\ell
 +O_b(u+\log(2\ell))\biggr\}.
 \end{split}
\]
By \eqref{eq-deficit} and Mertens' theorem,
\[
 \sum_{p\le z}\frac{\lambda(p)^2-1}{p}
 \le\log L(1,\Sym^2\phi)+O(\log(2\ell)).
\]
Substituting this estimate and dividing by $xL(1,\Sym^2\phi)$ gives
\begin{equation}\label{eq-curv}
 \begin{split}
 \frac{S_h^{\mathrm{good}}(x)}{xL(1,\Sym^2\phi)}
 \ll\exp\biggl\{&b\log L(1,\Sym^2\phi)
 +\frac{b^2(3+2b)}{2(1+b)^2}\ell+O_b(u+\log(2\ell))\biggr\}.
 \end{split}
\end{equation}
The small-value hypothesis and $x\le(3+T)^2$ give
\[
 \log L(1,\Sym^2\phi)\le-2b\log\log(3+T)\le-2b(\ell-\log2).
\]
Together with $u=o(\ell)$, this yields
\[
 \frac{S_h^{\mathrm{good}}(x)}{xL(1,\Sym^2\phi)}
 \ll\exp\left\{-\frac{b^2}{2}\ell+o(\ell)\right\}
 \ll(\log x)^{-\gamma},
\]
for sufficiently large $T$. Adding the contribution of the
integers with large smooth parts completes the proof.
\end{proof}
\section{Proof of Theorem~\ref{th-main}}\label{sec-proof}
\subsection{The spectral estimate}\label{sec-spectral}

\begin{proposition}\label{p-large}
For every $\phi$ as in Theorem~\ref{th-main},
\begin{equation}\label{eq-large}
 \left|\int_X\psi(z)|\phi(z)|^2\,d\mu(z)
       -\frac3\pi\int_X\psi(z)\,d\mu(z)\right|
 \ll_\psi\frac{(\log(3+T))^{-\sigma/2}}{L(1,\Sym^2\phi)}.
\end{equation}
\end{proposition}

\begin{proof}
We return to \eqref{Spectral_expansion} and make the dependence on
the spectral parameters in \eqref{bounds} explicit. Write
$\Delta u_j=(1/4+r_j^2)u_j$, where $r_j>1$ by
\cite[\S\S6.3--6.4]{BP}. Both periods involve the factor
\begin{equation}\label{eq-gamma-factor}
 G_T(r)=\frac{\cosh(\pi T)}{\pi^s}
 \frac{\Gamma(s/2)^2\Gamma(s/2+iT)\Gamma(s/2-iT)}{\Gamma(s)},
 \qquad s=\tfrac12+ir.
\end{equation}
The odd $u_j$ contribute zero since $|\phi|^2$ is even.
For even $u_j$ we apply Watson's formula \cite[Theorem~3]{W} to
$u_j,\phi,\overline\phi$. Using
$|\Gamma(1/2+it)|^2=\pi/\cosh(\pi t)$ \cite[(5.5.3)]{K}, we obtain
\begin{equation}\label{eq-wat}
 \langle u_j\phi,\phi\rangle^2
 =\frac{|G_T(r_j)|^2}{8}
 \frac{L(1/2,u_j)L(1/2,\Sym^2\phi\times u_j)}
      {L(1,\Sym^2u_j)L(1,\Sym^2\phi)^2}.
\end{equation}
Unfolding $\langle E(\cdot,s)\phi,\phi\rangle$ for $\Re s>1$ gives
the series in \eqref{eq-square-series} multiplied by
$2|\rho_\phi(1)|^2(2\pi)^{-s}I_T(s)$, since the positive and negative
indices in \eqref{eq-fourier} contribute equally. Using
\eqref{eq-rho-normalization} and \eqref{eq-mellin}, we obtain by
continuation to $s=\tfrac12+ir$
\begin{equation}\label{eq-eis}
 \langle E_r\phi,\phi\rangle
 =\frac{G_T(r)}{2}
 \frac{\zeta(s)L(s,\Sym^2\phi)}{\zeta(2s)L(1,\Sym^2\phi)}.
\end{equation}
The exponential decay of $\phi$ permits continuation under the
integral, since $E(z,s)$ grows at most polynomially in the cusp
height on compact sets of $s$ away from its poles. At $r=0$ we
take the limiting value.

Put $v=|r|$ and $M=(1+|2T-v|)(1+2T+v)$. By Stirling's formula
\cite[(5.11.1)]{K} applied to \eqref{eq-gamma-factor},
\begin{equation}\label{eq-real-quotient}
 |G_T(r)|^2\asymp\frac{e^{-\pi(v-2T)_+}}{(1+v)M^{1/2}}.
\end{equation}
For fixed $r$ this gives the factor $T^{-1}$ in \eqref{bounds}.
With $v=r_j$ in the cuspidal case, the archimedean parameters give
\begin{equation}\label{eq-conductors}
 \begin{aligned}
 C(\Sym^2\phi\times u_j)&\asymp(1+v)^2M^2,\qquad
 C(u_j)\asymp(1+v)^2,\\
 C(\Sym^2\phi\otimes|\det|^{ir})&\asymp(1+v)M.
 \end{aligned}
\end{equation}
Since $M\ge1+2T+v$, the logarithms of both conductors involving
$\phi$ are $\gg\log(3+T)$ even when $v$ is close to $2T$.

Put $\tau=(10^{17}\cdot3^3)^{-1}$. By \eqref{eq-conductors} and
the weak subconvexity estimates of Soundararajan and Thorner
\cite[Corollary~2.7]{ST}, we have
\[
 \begin{aligned}
 |L(1/2,u_j)L(1/2,\Sym^2\phi\times u_j)|
 &\ll(1+v)M^{1/2}(\log(3+T))^{-\sigma},\\
 |L(1/2+ir,\Sym^2\phi)|
 &\ll(1+v)^{1/4}M^{1/4}(\log(3+T))^{-\tau}.
 \end{aligned}
\]
Here we used $|L(1/2,u_j)|\ll(1+v)^{1/2}$ and
$|L(3/2,\Sym^2\phi\times u_j)|\ll1$ \cite[Example~3]{ST}
in the first estimate. The second follows by applying the corollary
to the cuspidal unitary twist $\Sym^2\phi\otimes|\det|^{ir}$, so
the implied constant is uniform in both $\phi$ and $r$.
In \eqref{eq-wat} the factor $(1+v)M^{1/2}$ cancels by
\eqref{eq-real-quotient}. On taking square roots we save a factor of
$(\log(3+T))^{\sigma/2}$ at a cost of
$L(1,\Sym^2u_j)^{-1/2}\ll\sqrt{\log(3+v)}$ by Lemma~\ref{l-adj}.
In \eqref{eq-eis} the powers of $M$ cancel and we are left with
$(1+v)^{-1/4}$. For the zeta factors we use
\[
 |\zeta(1/2+ir)|\ll1+v,\qquad
 |\zeta(1+2ir)^{-1}|\ll\log(3+v).
\]
The first bound follows by partial summation. The second is classical
for large $|r|$ \cite[\S3.11, p.~60]{Tit}. Since $\zeta$ has no zeros
on $\Re s=1$ \cite[\S3.3]{Tit} and a simple pole at $s=1$, the
reciprocal is bounded on compact intervals and vanishes at $r=0$.
As $\tau>\sigma/2$, we obtain
\begin{equation}\label{eq-period}
 \begin{aligned}
 |\langle u_j\phi,\phi\rangle|
 &\ll (1+r_j)^2\frac{(\log(3+T))^{-\sigma/2}}{L(1,\Sym^2\phi)},\\
 |\langle E_r\phi,\phi\rangle|
 &\ll (1+|r|)^2\frac{(\log(3+T))^{-\sigma/2}}{L(1,\Sym^2\phi)}.
 \end{aligned}
\end{equation}

Finally, we apply Cauchy--Schwarz to the sum and integral in
\eqref{Spectral_expansion} with weight $(5/4+v^2)^3$ on the
coefficients of $\psi$. Plancherel bounds their weighted norm by
$\|(1+\Delta)^3\psi\|_2$, while \eqref{eq-period} leaves the weight
\[
 (1+v)^4(5/4+v^2)^{-6}\ll(1+v)^{-8}.
\]
By \cite[Theorem~1.1]{BP} and monotonicity,
$\#\{j:r_j\le R\}\ll(1+R)^2$. Thus the weight is summable over
the $r_j$ and integrable on $\RR$, proving \eqref{eq-large}.
\end{proof}
\subsection{Unfolding the mass integral}\label{sec-geometry}

To make the diagonal contribution small, we subtract the mean of
$\psi$ before unfolding an incomplete Eisenstein series. Since
$\psi-\bar\psi$ equals $-\bar\psi$ high in the cusp, we also need
to control the mass of $\phi$ there.

\begin{proposition}\label{p-physical}
For sufficiently large $T$, suppose that
$L(1,\Sym^2\phi)<(\log(3+T))^{-2b}$. For $4\le Y\le\log(3+T)$ one has
\begin{equation}\label{eq-small}
 \left|\int_X\psi(z)|\phi(z)|^2\,d\mu(z)
       -\frac3\pi\int_X\psi(z)\,d\mu(z)\right|
 \ll_\psi Y^{-1/4}\log(2Y)
          +Y(\log(3+T))^{-\gamma}+T^{-1/2}.
\end{equation}
\end{proposition}

\begin{proof}
Fix a nonnegative, nonzero $g\in C_c^\infty(1,2)$, and put
\[
 c_g=\frac3\pi\int_1^2g(v)\frac{dv}{v^2},\qquad
 \mathcal E_Y(z)=\sum_{\gamma\in\Gamma_\infty\backslash\Gamma}
                  g\bigl(Y\Im(\gamma z)\bigr).
\]
On the strip $0\le x<1$, use the measure
\begin{equation}\label{eq-strip-measure}
 d\nu_Y=\frac{g(Yy)}{c_gY}\,\frac{dx\,dy}{y^2}.
\end{equation}
This measure has mass $\pi/3$ and support in $1/Y<y<2/Y$.

By Holowinsky's proof of Lemma~3.1a \cite[p.~1508]{HMass},
\begin{equation}\label{eq-lattice}
 \mathcal E_Y(z)=c_gY+O_g(\sqrt{Yy})\qquad(y>1/2),
\end{equation}
with the leading constant identified by unfolding
$\langle\mathcal E_1,1\rangle=\int g(v)\,dv/v^2$.
On the standard fundamental domain
$\mathbb X=\{z=x+iy\in\HH:|x|\le1/2,\ |z|\ge1\}$, we have $\mathcal E_Y=0$
for $y>Y$. Indeed, the identity term lies above the support of $g$, and every
other term has $Y\Im(\gamma z)\le Y/y<1$.
Together with \eqref{eq-lattice}, this gives $0\le\mathcal E_Y\ll Y$ on
$\mathbb X$.

Soundararajan \cite[Proposition~2]{CUSP} proved that for either parity
\begin{equation}\label{eq-cusp-mass}
 \int_{\mathbb X\cap\{y\ge R\}}|\phi|^2\,d\mu
 \ll\frac{1+\log R}{\sqrt R}\qquad(R\ge1).
\end{equation}
On $\mathbb X$ below height $\sqrt Y$, the ratio
$\mathcal E_Y/(c_gY)$ is $1+O(Y^{-1/4})$ by \eqref{eq-lattice}.
Above this height the ratio is bounded and the mass of $\phi$ is
$O(Y^{-1/4}\log(2Y))$ by \eqref{eq-cusp-mass}. Inserting
$\mathcal E_Y/(c_gY)$ and unfolding, we obtain
\begin{align}
 \int_X(\psi-\bar\psi)|\phi|^2\,d\mu
 &=\int(\psi-\bar\psi)|\phi|^2\,d\nu_Y
     +O_\psi\bigl(Y^{-1/4}\log(2Y)\bigr),\label{eq-center}\\
 \int|\phi|^2\,d\nu_Y
 &=\frac1{c_gY}\int_X\mathcal E_Y|\phi|^2\,d\mu\ll1.\notag
\end{align}

Write $\psi_h(y)=\int_0^1\psi(x+iy)e(-hx)\,dx$. For $y>0$ we have
\begin{equation}\label{eq-horizontal-decay}
 |\psi_0(y)-\bar\psi|\ll_\psi\sqrt y,\qquad
 |\psi_h(y)|\ll_\psi\min\{1,(|h|y)^{-4}\}\quad(h\ne0).
\end{equation}

To prove the first bound, fix a compact interval $J\subset(0,\infty)$.
The rectangle $[0,1]\times J$ meets only finitely
many translates of $\mathbb X$. Thus \eqref{eq-spec} converges in
$L^2$ on this rectangle, and its horizontal means converge in $L^2(J)$.
The cusp forms have mean zero. By Cauchy--Schwarz and Plancherel
applied to $(1+\Delta)\psi$, the coefficients $\langle\psi,E_r\rangle$
are integrable in $r$. Hence the integral of the constant term
\eqref{eq-scattering} converges uniformly on $J$, and by continuity
\[
 \psi_0(y)-\bar\psi=\frac1{4\pi}\int_{\RR}\langle\psi,E_r\rangle
 \bigl(y^{1/2+ir}+\varphi(1/2+ir)y^{1/2-ir}\bigr)\,dr
 \qquad(y>0).
\]
Since $|\varphi(1/2+ir)|=1$, this proves the first bound in
\eqref{eq-horizontal-decay}. The second follows from the boundedness
of $\psi$ and $y^4\partial_x^4\psi$ by integrating by parts four times
when $|h|y>1$.

Since $y\asymp Y^{-1}$ on the support of $d\nu_Y$, it follows from
\eqref{eq-center} and \eqref{eq-horizontal-decay} that
\[
 \int(\psi-\bar\psi)|\phi|^2\,d\nu_Y
 =\int(\psi-\psi_0(y))|\phi|^2\,d\nu_Y+O_\psi(Y^{-1/2}).
\]
The function $\psi-\psi_0(y)$ has mean zero on every horizontal
line. Thus only the off-diagonal terms contribute when we insert
the Fourier expansion of $\phi$ into the integral on the right.

Set $N=\lceil8(3+T)Y\rceil$, and let $\phi_N$ be the sum in
\eqref{eq-fourier} over $0<|n|\le N$.
The bound $|K_{iT}(w)|\le e^{-w}\sqrt{\pi/(2w)}$ from
\cite[(10.32.9)]{K}, together with $|\lambda(n)|\le2n^{1/2+\theta}$,
\eqref{eq-rho-normalization} and
$L(1,\Sym^2\phi)^{-1}\ll\log(3+T)$, gives
$|\phi-\phi_N|\ll e^{-2T}$ on the support of $d\nu_Y$. There
$Ny\ge N/Y\ge8(3+T)$, so the exponential decay absorbs the
normalization and coefficient factors. Since the strip mass in
\eqref{eq-center} is bounded,
\begin{equation}\label{eq-truncated-mass}
 \|\phi-\phi_N\|_{L^2(d\nu_Y)}\ll e^{-2T},\qquad
 \int|\phi_N|^2\,d\nu_Y\ll1.
\end{equation}
By Cauchy--Schwarz we may therefore replace $\phi$ by $\phi_N$ in
the integral against the bounded function $\psi-\psi_0(y)$ at a
cost of $O_\psi(e^{-2T})$.

For $n\ne m$, integration in $x$ picks out $\psi_{m-n}(y)$.
With $v=Yy$ we obtain
\begin{equation}\label{eq-kernel}
 \begin{aligned}
 \int(\psi-\psi_0(y))|\phi_N|^2\,d\nu_Y
 &=\frac1{c_gY}\sum_{\substack{0<|n|,|m|\le N\\n\ne m}}
   \rho_\phi(n)\overline{\rho_\phi(m)}\\
 &\quad\times\int_1^2 g(v)\psi_{m-n}(v/Y)
 K_{iT}(2\pi|n|v/Y)K_{iT}(2\pi|m|v/Y)\,\frac{dv}{v}.
 \end{aligned}
\end{equation}
For $1\le v\le2$, \eqref{eq-horizontal-decay} gives
$|\psi_{m-n}(v/Y)|\ll_\psi w_Y(|m-n|)$, where
$w_Y(h)=\min\{1,(Y/h)^4\}$ for $h\ge1$. To bound the average of
the Bessel factors uniformly in $m$ and $n$, we use the following
form of Holowinsky's estimate
\cite[Appendix~B, Theorem~B.5]{H}.
\begin{equation}\label{eq-bessel-integrated}
 \cosh(\pi T)\int_1^2K_{iT}(kv)^2\,\frac{dv}{v}\ll T^{-1}
 \qquad(T\ge1,\ k>0).
\end{equation}
For a direct proof, write $K(w)=K_{iT}(w)$. The Bessel
equation \cite[(10.25.1)]{K} gives
\[
 w^2K'(w)^2+(T^2-w^2)K(w)^2
 =2\int_w^\infty tK(t)^2\,dt\le 2I_T(2)=\frac{\pi T}{\sinh(\pi T)}.
\]
Indeed, the derivative of the left side is $-2wK(w)^2$, and $K$ and
$K'$ decay exponentially at infinity by \cite[(10.32.9)]{K}.
The last equality follows from \eqref{eq-mellin}.
If $k\le T/4$, then $kv\le T/2$ on $[1,2]$, so $K(kv)^2\ll T^{-1}e^{-\pi T}$.
For $k>T/4$ the integral in \eqref{eq-bessel-integrated} is at most
$k^{-2}I_T(2)$. By Cauchy--Schwarz, \eqref{eq-bessel-integrated} also
holds with $K(kv)^2$ replaced by $|K(kv)K(k'v)|$ for any $k'>0$.

Applying this bound in \eqref{eq-kernel} with $k=2\pi|n|/Y$ and
$k'=2\pi|m|/Y$, we obtain by \eqref{eq-rho-normalization}
\begin{equation}\label{eq-weighted-kernel}
 \left|\int(\psi-\psi_0(y))|\phi_N|^2\,d\nu_Y\right|
 \ll_\psi\frac1{TYL(1,\Sym^2\phi)}
 \sum_{\substack{0<|n|,|m|\le N\\n\ne m}}
 w_Y(|m-n|)|\lambda(|n|)\lambda(|m|)|.
\end{equation}
If $n$ and $m$ have opposite signs, then $h=|m-n|=|n|+|m|\le2N$.
For fixed $h$ there are $O(h)$ such pairs and the coefficient product
is $O(h^{1+2\theta})$. Their total contribution is
\begin{equation}\label{eq-opposite-signs}
 \ll_\psi\frac1{TYL(1,\Sym^2\phi)}
       \sum_{h\ge1}h^{2+2\theta}w_Y(h)
 \ll_\psi\frac{Y^{2+2\theta}}{TL(1,\Sym^2\phi)}\ll T^{-1/2}.
\end{equation}
Here $2\theta<1$, $Y\le\log(3+T)$ and
$L(1,\Sym^2\phi)^{-1}\ll\log(3+T)$.

For indices of the same sign, $\{|n|,|m|\}=\{j,j+h\}$ with
$h=|m-n|$ and $1\le j\le N-h$. Each pair occurs at most four times.
Extending the sum to $j\le N$ gives $S_h(N)$ as defined after
Proposition~\ref{th-shift}. The error in \eqref{eq-center} absorbs
the diagonal and truncation errors, so
\begin{equation}\label{eq-weighted-shifts}
 \begin{aligned}
 &\left|\int_X\psi(z)|\phi(z)|^2\,d\mu(z)
       -\frac3\pi\int_X\psi(z)\,d\mu(z)\right|\\
 &\quad\ll_\psi Y^{-1/4}\log(2Y)+T^{-1/2}
       +\frac{N}{TY}\sum_{1\le h\le N}w_Y(h)
        \frac{S_h(N)}{N L(1,\Sym^2\phi)}.
 \end{aligned}
\end{equation}
For large $T$ we have $3+T\le N\le(3+T)^2$. By
Proposition~\ref{th-shift} with $x=N$, the last term is
\begin{equation}\label{eq-same-signs}
 \ll\frac{N}{TY}(\log N)^{-\gamma}\sum_{h\ge1}w_Y(h)
 \ll Y(\log(3+T))^{-\gamma},
\end{equation}
where we used $N\asymp TY$ and split the sum at $h=Y$.
This proves \eqref{eq-small}.
\end{proof}
\subsection{Choice of parameters}\label{sec-assembly}

\begin{proof}[Proof of Theorem~\ref{th-main}]
Suppose first that $L(1,\Sym^2\phi)\ge(\log(3+T))^{-2b}$.
Proposition~\ref{p-large} bounds the error in \eqref{eq-main} by
$O_\psi((\log(3+T))^{-\sigma/2+2b})$. Here
$\sigma/2-2b=1/(2\cdot10^{17}6^3)-2\cdot10^{-21}>10^{-46}$.

In the complementary range
$L(1,\Sym^2\phi)<(\log(3+T))^{-2b}$ we apply
Proposition~\ref{p-physical}. We need $Y$ to grow with $T$ so that the
unfolding and diagonal errors decay. The factor $Y$ from summing the
shifts limits how fast it can grow. We take
\begin{equation}\label{eq-geometric-parameters}
 Y=(\log(3+T))^{\gamma/10},\qquad N=\lceil8(3+T)Y\rceil.
\end{equation}
For sufficiently large $T$, these parameters satisfy
$4\le Y\le\log(3+T)$ and $3+T\le N\le(3+T)^2$. The shifted sums give
$Y(\log(3+T))^{-\gamma}=(\log(3+T))^{-9\gamma/10}$, while
$\log(2Y)\ll Y^{1/8}$ gives
\[
 Y^{-1/4}\log(2Y)\ll(\log(3+T))^{-\gamma/80}.
\]
The unfolding
error gives the weakest logarithmic saving. Thus
\[
 \left|\int_X\psi(z)|\phi(z)|^2\,d\mu(z)
       -\frac3\pi\int_X\psi(z)\,d\mu(z)\right|
 \ll_\psi (\log(3+T))^{-\gamma/80}+T^{-1/2}.
\]
Since $\gamma/80=10^{-42}/960>10^{-46}$, this proves \eqref{eq-main}
for sufficiently large $T$. For bounded $T$ the unit mass of $\phi$
and $|\bar\psi|\le\|\psi\|_\infty$ give an error at most
$2\|\psi\|_\infty$. Enlarging the implied constant covers this range.
\end{proof}

\section*{Disclosure of AI use}
The proof presented in this paper was developed through a series of mathematical discussions with ChatGPT Astra (OpenAI), guided by the author. The model contributed substantially to the proof strategy and the development of the arguments. ChatGPT and Codex were also used in the preparation and revision of the manuscript. The author takes responsibility for the mathematical content and the final text.

\providecommand{\bysame}{\leavevmode\hbox to3em{\hrulefill}\thinspace}
\providecommand{\MR}{\relax\ifhmode\unskip\space\fi MR }
\providecommand{\MRhref}[2]{%
  \href{http://www.ams.org/mathscinet-getitem?mr=#1}{#2}
}
\providecommand{\href}[2]{#2}

\end{document}